\documentclass[12pt, reqno]{amsart}
\usepackage[margin=1in]{geometry}
\usepackage{amssymb,latexsym,amsmath,amscd,amsfonts}
\usepackage{latexsym}
\usepackage[mathscr]{eucal}
\usepackage{bm}
\usepackage{mathptmx}
\usepackage{tabularx}
\usepackage{amssymb}
\usepackage{tikz}
\usepackage{amsthm}
\usepackage{ragged2e}
\usepackage{dcolumn}
\usepackage[all]{xy}
\usepackage{xcolor}
\usepackage{enumitem}
\usepackage[utf8]{inputenc}

\def \qed {\hfill \vrule height6pt width 6pt depth 0pt}
\def\textmatrix#1&#2\\#3&#4\\{\bigl({#1 \atop #3}\ {#2 \atop #4}\bigr)}
\def\dispmatrix#1&#2\\#3&#4\\{\left({#1 \atop #3}\ {#2 \atop #4}\right)}
\newcommand{\beg}{\begin{equation}}
	\newcommand{\eeg}{\end{equation}}
\newcommand{\ben}{\begin{eqnarray*}}
	\newcommand{\een}{\end{eqnarray*}}

\newtheorem{thm}{Theorem}[section]
\newtheorem{cor}[thm]{Corollary}

\numberwithin{equation}{section} \theoremstyle{definition}
\newtheorem{defn}[thm]{Definition}
\newtheorem{rem}[thm]{Remark}

\newtheorem{eg}[thm]{Example}

\newcommand{\E}{\mathbb{E}}
\newcommand{\EC}{\overline{\mathbb{E}}}
\newcommand{\Q}{\mathbb{H}}
\newcommand{\C}{\mathbb{C}}
\newcommand{\B}{\mathbb{B}}
\newcommand{\G}{\mathbb{G}}
\newcommand{\Gg}{\mathbb{G}_2}
\newcommand{\D}{\mathbb{D}}
\newcommand{\T}{\mathbb{T}}
\newcommand{\N}{\mathbb{N}}
\newcommand{\Z}{\mathbb{Z}}
\newcommand{\Pe}{\mathbb{P}}
\newcommand{\HS}{\mathcal{H}}
\newcommand{\CQ}{\overline{\mathbb{H}}}
\newcommand{\PC}{\overline{\mathbb{P}}}

\newcommand{\DC}{\overline{\mathbb{D}}}

\newcommand{\V}{\mathbb{V}}

\title[On rational dilation on two domains associated with the $\mu$-synthesis]{On rational dilation on two domains associated with the $\mu$-synthesis}
\author[Pal and Tomar]{Sourav Pal and Nitin Tomar}

\address[Sourav Pal]{Mathematics Department, Indian Institute of Technology Bombay,
	Powai, Mumbai - 400076, India.} \email{souravmaths@gmail.com , sourav@math.iitb.ac.in}

	\address[Nitin Tomar]{Statistics and Mathematics Unit, Indian Statistical Institute, Bangalore, Karnataka - 560059, India.} \email{tomarnitin414@gmail.com}		



\begin{document}
	
	\maketitle

	\begin{abstract}
		
We study operator tuples associated with the hexablock $\mathbb H$ and the pentablock $\mathbb P$, which are domains in $\mathbb C^4$ and $\mathbb C^3$, respectively. These are defined as
\[
\mathbb H= \left\{(a, x_1, x_2, x_3) \in \C \times \E :  \sup_{z_1, z_2 \in \mathbb D}\left|\frac{a\sqrt{(1-|z_1|^2)(1-|z_2|^2)}}{1-x_1z_1-x_2z_2+x_3z_1z_2}\right|<1 \right\},
\]
where $\mathbb E=\{(x_1, x_2, x_3): 1-x_1z_1-x_2z_2+x_3z_1z_2 \ne 0 \ \text{for all} \ |z_1|, |z_2| \leq 1\}$ is the tetrablock, and
\[
\mathbb P=\left\{(a, s, p) \in \mathbb C \times \mathbb G_2: \sup_{z \in \mathbb D} \left|\frac{a(1-|z_1|^2)}{1-sz+pz^2}\right|<1 \right\},
\]
where $\mathbb G_2=\{(z_1+z_2, z_1z_2): |z_1|, |z_2| \leq 1\}$ is the symmetrized bidisc. An \textit{$\mathbb H$-contraction} is a commuting quadruple of operators having $\overline{\mathbb H}$ as a spectral set. An \textit{$\mathbb H$-unitary} is a commuting quadruple of normal operators having its Taylor-joint spectrum inside the distinguished boundary $b\mathbb H$ of $\overline{\mathbb H}$. Also, an \textit{$\mathbb H$-isometry} is the restriction of an $\mathbb H$-unitary to a joint invariant subspace. Similarly, one defines operators associated with the pentablock. In this article, we establish the failure of rational dilation on the domains $\mathbb H$ and $\mathbb P$.  We then find necessary and sufficient condition such that an $\mathbb H$-contraction $(A, X_1, X_2, X_3)$ admits a dilation to an $\mathbb H$-isometry $(V, V_1, V_2, V_3)$ with $V_3$ being the minimal isometric dilation of $X_3$. We also present an explicit construction of such a dilation. As an application of the theory of $\mathbb H$-contractions, we recover several known results on $\mathbb P$-contractions.
	\end{abstract}

	\section{Introduction} \label{sec_intro}

	\noindent Throughout the paper, all operators are bounded linear maps on complex Hilbert spaces. The algebra of operators on a Hilbert space $\HS$ is denoted by $\mathcal B(\HS)$. For a contraction $T$, we denote by $D_T=(I-T^*T)^{1\slash 2}$ and the range closure of $D_T$ by $\mathcal{D}_T$. Several classical domains such as the unit disc $\mathbb D$, the bidisc $\mathbb D^2$ and the Euclidean unit ball $\mathbb B_2$ in $\mathbb C^2$ have been explored from both function and operator theoretic perspective. In addition to these classical examples, the study of domains originating from the $\mu$-synthesis problem has developed into an active area of research. Let $E$ be a linear subspace of $M_n(\mathbb C)$. The structured singular value associated with $E$ is the function $\mu_E:M_n(\mathbb C)\to[0,\infty)$ defined by
	\[
	\mu_E(A)=1\slash \inf\{\|X\|:X\in E,\ \det(I-AX)=0\},
	\]
	where $\mu_E(A)=0$ if no $X\in E$ satisfies $\det(I-AX)=0$. Here $\|\cdot\|$ denotes the operator norm on $M_n(\mathbb C)$ and $I$ is the identity matrix. The associated $\mu$-synthesis problem concerns the existence of holomorphic interpolants subject to a constraint imposed by $\mu_E$. More precisely, given distinct points $\lambda_1,\ldots,\lambda_m\in\mathbb D$ and matrices $A_1,\ldots,A_m\in M_n(\mathbb C)$, one asks if there exists a holomorphic map $F:\mathbb D\to M_n(\mathbb C)$ such that
	$F(\lambda_j)=A_j$ for $1\leq j\leq m$ and $\mu_E(F(\lambda))\leq 1$ for every $\lambda\in\mathbb D$. Two familiar interpolation problems arise as particular cases. When $E=M_n(\mathbb C)$, one has $\mu_E(A)=\|A\|$ and the $\mu$-synthesis problem becomes the matricial Nevanlinna-Pick interpolation problem (see \cite{Foias_Frazho}). On the other hand, if $E=\{\alpha I:\alpha\in\mathbb C\}$, then $\mu_E$ is the spectral radius and the $\mu$-synthesis problem reduces to the spectral Nevanlinna-Pick problem (see \cite{AglerV, Costara2005_II}). Further discussion of the role of the structured singular value in control theory can be found in \cite{Doyle, Francis}. We now recall the domains in $\mathbb C^n$ that arise from particular choices of the linear subspace $E$. Let $E_1$, $E_2$ and $E_3$ denote, respectively, the subspaces of $M_2(\mathbb C)$ consisting of all scalar matrices, diagonal matrices and upper triangular matrices with equal diagonal entries. The corresponding $\mu$-synthesis problems give rise to the symmetrized bidisc $\mathbb G_2$, the tetrablock $\mathbb E$ and the pentablock $\mathbb P$, respectively. These domains can be described as follows:
	{\fontsize{10.7}{14}\selectfont
		\begin{equation}\label{eqn_domains}
			\left.
			\begin{aligned}
				\Gg&=\{(\text{tr}(A), \det(A)): A \in M_2(\C), \mu_{E_1}(A)<1\}
				=\{(\text{tr}(A), \det(A)): A \in M_2(\C), \|A\|<1\},\\[1mm]
				\E&=\{(a_{11}, a_{22}, \det(A)): A \in M_2(\C), \mu_{E_2}(A)<1\}
				=\{(a_{11}, a_{22}, \det(A)): A \in M_2(\C), \|A\|<1\},\\[1mm]
				\Pe&=\{(a_{21}, \text{tr}(A), \det(A)): A \in M_2(\C), \mu_{E_3}(A)<1\}
				=\{(a_{21}, \text{tr}(A), \det(A)): A \in M_2(\C), \|A\|<1\},
			\end{aligned}
			\right\}
		\end{equation}
	}
	\par \noindent 
	for $A=(a_{ij})_{i, j=1}^2 \in M_2(\C)$. Here $\text{tr}(A)$ and $\det(A)$ denotes the trace and determinant of $A \in M_2(\C)$, respectively. The domains $\G_2, \E$ and $\Pe$ were introduced in \cite{AglerII}, \cite{Abouhajar} and \cite{Agler}, respectively. Their complex-geometric, function-theoretic and operator-theoretic aspects have since been investigated extensively. The reader is referred to \cite{AglerII, AglerV, AglerVI, Bhattacharyya, Costara2005_II} for the symmetrized bidisc, \cite{Abouhajar, Bhattacharyya-01, Mandal, PalI} for the tetrablock and \cite{Agler, Kosinski, PalN, Su, SuII} for the pentablock. The three linear subspaces $E_1$, $E_2$ and $E_3$ are contained in the space $E_4$ of all upper triangular matrices in $M_2(\mathbb C)$. This suggests studying the $\mu$-synthesis problem associated with $E_4$ as well. In this direction, the authors of \cite{Biswas-Pal} introduced the hexablock $\mathbb H$, which is a domain in $\mathbb C^4$ defined as
	\[
\mathbb H= \left\{(a, x_1, x_2, x_3) \in \C \times \E :  \sup_{z_1, z_2 \in \mathbb D}\left|\frac{a\sqrt{(1-|z_1|^2)(1-|z_2|^2)}}{1-x_1z_1-x_2z_2+x_3z_1z_2}\right|<1 \right\}.
	\]
The connection between $\mathbb H$ and $\mu$-synthesis problem can be made explicit by considering the sets
	\[
	\Q_\mu
	=\{\pi(A):A\in M_2(\mathbb C), \ \mu_{E_4}(A)<1\}
	\quad \text{and} \quad  \mathbb{H}_N
	=\{\pi(A):A\in M_2(\mathbb C), \ \|A\|<1\},
	\]
	where $\pi(A)=(a_{21},a_{11},a_{22},\det(A))$ for $A=(a_{ij}) \in M_2(\C)$. The sets $\Q_\mu$ and $\Q_N$ are called the $\mu$-hexablock and the normed hexablock, respectively. In contrast with the descriptions in \eqref{eqn_domains}, these two sets do not coincide and neither is a domain in $\mathbb C^4$. However, we have 
	\[
	\Q= \text{int}(\overline{\Q}_\mu)=\text{int}\left(\widehat{\overline{\Q}_N}\right), 
	\]
	where $\widehat{\overline{\Q}_N}$ is the polynomial convex hull of $\overline{\Q}_N$ and $\text{int}(X)$ denotes the interior of a given topological space $X$. For further details on the origin, function and operator theory of $\Q$, we refer the reader to \cite{Biswas-Pal, Biswas-Pal2, Biswas-Pal3, Pal_Oper_hexa, Su, SuII}. In this article, we explore the operator theory on $\Q$ and $\Pe$. Thus, our primary objects of study are commuting tuples of operators for which the closures of these domains are spectral sets.
	
	\begin{defn}
		Let $K \subseteq \C^n$ be a polynomially convex compact set. We say that $K$ is a \textit{spectral set} for a commuting tuple of operators $\underline{T}=(T_1, \dotsc, T_n)$ if for every polynomial $p$ in $n$-variables, 
		\begin{equation}\label{eqn_spec}
			\|p(\underline T) \| \leq \sup \{|p(z_1, \dotsc, z_n)| : (z_1, \dotsc, z_n)\in K\} = \|p\|_{\infty, \, K \,}.
		\end{equation}	
		We say that $K$ is a \textit{complete spectral set} for $\underline T$ if for every matricial polynomial $p$ in $n$-variables, 
		\[
		\|p(\underline T) \| \leq \sup \{\|p(z_1, \dotsc, z_n)\| : (z_1, \dotsc, z_n)\in K\}. 
		\]	
		Let $\Omega \subseteq \mathbb{C}^n$ be a bounded domain such that $\overline{\Omega}$ is polynomially convex. A commuting $n$-tuple of operators $(T_1,\dotsc,T_n)$ is said to be an \textit{$\Omega$-contraction} (or equivalently, \textit{$\overline{\Omega}$-contraction}) if $\overline{\Omega}$ is a spectral set for $(T_1,\dotsc,T_n)$.
	\end{defn}

 Unitaries and isometries are particular classes of contractions. A unitary is a normal operator having its spectrum on the unit circle $\T$ and an isometry is the restriction of a unitary to an invariant subspace. In an analogous manner, one defines unitary and isometry associated with the hexablock. To do so, we briefly discuss the notion of distinguished boundary. For a bounded domain $\Omega  \subset \C^n$, the distinguished boundary of $\overline{\Omega}$, denoted by $b\Omega$, is defined to be the Shilov boundary of the algebra of functions which are continuous on $\overline{\Omega}$ and analytic on $\Omega$.

\begin{defn}
	A commuting quadruple $(A, X_1, X_2, X_3)$ of commuting operators acting on a Hilbert space $\HS$ is called 
	\begin{itemize}
		
		\item[(i)] an $\Q$-\textit{unitary} if $A, X_1, X_2, X_3$ are normal and the polynomial joint spectrum $\sigma_T(A, X_1, X_2, X_3)$ lies in $b \Q$;
		
		\item[(ii)] an $\Q$-\textit{isometry} if there is a Hilbert space $\mathcal K \supseteq \HS$ and an $\Q$-unitary $(U, U_1, U_2, U_3)$ on $\mathcal K$ such that $\HS$ is a joint invariant subspace of $U, U_1, U_2, U_3$ and 
		\[
		(A, X_1, X_2, X_3)=(U|_{\HS}, U_1|_{\HS}, U_2|_{\HS}, U_3|_\HS);
		\]
		\item[(iii)] a \textit{completely non-unitary $\Q$-contraction} or simply a \textit{c.n.u. $\Q$-contraction} if $(A, X_1, X_2, X_3)$ is an $\Q$-contraction and there is no closed joint reducing subspace of $A, X_1, X_2, X_3$ restricted to which $(A, X_1, X_2, X_3)$ becomes an $\Q$-unitary.
	\end{itemize}
	Similarly, one defines unitary, isometry and co-isometry for the classes of $\Pe$-contractions, $\overline{\B}_2$-contractions, $\E$-contractions and $\Gamma$-contractions. Here, $\Gamma$ is the closure of $\G_2$. Moreover, an isometry (on $\HS$) associated with a domain is called \textit{pure} if there is no non-zero joint reducing subspace of the isometry on which it acts like a unitary associated with the domain. 
\end{defn}
	
	\begin{rem}
	The notion of unitaries associated with $\D^2, \B_2, \G_2, \E, \Pe$ and $\Q$ can equivalently be defined using the Taylor joint spectrum in place of the polynomial joint spectrum. These two notions coincide in the present setting since the closure of each of these domains is a polynomially convex. We do not pursue this point further, as it is not needed here.
\end{rem}

One of the most fundamental results in operator theory is Arveson's dilation theorem \cite{ArvesonII}, which establishes a connection between complete spectral sets
and normal dilations. More precisely, let $K\subseteq\mathbb C^n$ be a compact set and let $\underline T=(T_1,\ldots,T_n)$ be a commuting tuple of operators for which $K$ is a spectral set. If $K$ is a complete spectral set for $\underline T$, then there exists a commuting tuple of normal operators $\underline N=(N_1,\ldots,N_n)$ on a larger Hilbert space such that
$\sigma_T(\underline N)\subseteq bK$ and 
\[
f(\underline{T})=P_{\HS}f(\underline{N})|_{\HS}
\]
for every $f$ in the algebra $\operatorname{Rat}(K)$ of rational functions on $K$ with singularities off $K$. The existence of such a tuple $\underline N$ is called a \textit{normal
boundary dilation} (or, \textit{rational dilation}) of $\underline T$. Conversely, if $\underline{T}$ admits a normal boundary dilation, then $K$ is a complete spectral set for $\underline T$. Thus, the complete spectral set property is equivalent to the existence of a normal boundary dilation. Given a bounded domain $\Omega\subseteq\mathbb C^n$, the rational dilation problem asks if every $\Omega$-contraction admits an $\Omega$-unitary dilation. Equivalently, the problem asks whether every $\Omega$-contraction has $\overline{\Omega}$ as a complete spectral set.  The rational dilation problem has been studied extensively for bounded domains in $\mathbb C^n$, with both positive and negative answers known. Rational dilation holds on the disc \cite{SzNagy1953}, the bidisc \cite{Ando1963}, the symmetrized bidisc \cite{AglerII, Bhattacharyya} and the annulus \cite{Agler1985}. In contrast, Parrott \cite{Parrott1970} established the failure of rational dilation on the tridisc $\mathbb D^3$. More recently, the authors of \cite{Mandal} proved that rational dilation also fails on the tetrablock. Thus, among the domains arising from the $\mu$-synthesis problems discussed above, the rational dilation problem has been settled for $\mathbb G_2$ and $\mathbb E$. The question remains open for the domains $\mathbb H$ and $\mathbb P$. In this work, we address the rational dilation problem on these two domains. In fact, we construct in Section \ref{sec_counter} explicit $\mathbb H$-contractions and $\mathbb P$-contractions that do not admit normal boundary dilations. We also give matrix-valued polynomials for which the corresponding matricial von Neumann inequalities fail. Thus, we arrive at the following result.

\begin{thm}
	Rational dilation fails on the hexablock $\Q$ and the pentablock $\Pe$. 
	\end{thm} 

To prove the above theorem, we use the following result connecting operator theory on $\mathbb H$ with that on the domains $\mathbb B_2$, $\mathbb G_2$, $\mathbb E$ and $\mathbb P$. We also capitalize on the examples constructed in \cite{Misra, Misra_II} of $\mathbb B_2$-contractions that do not admit rational dilations.

\begin{thm}[\cite{Pal_Oper_hexa}, Theorem 2.13]\label{thm_connectII}
	Let $A, X_1, X_2, X_3, S$ and $P$ be operators on a Hilbert space $\HS$. Then the following holds.
	\begin{enumerate}
		\item $(A, X_1)$ is a $\B_2$-contraction if and only if $(A, X_1, 0, 0)$ is an $\Q$-contraction.
		\item $(X_1, X_2, X_3)$ is an $\E$-contraction if and only if $(0, X_1, X_2, X_3)$ is an $\Q$-contraction.
		\item $(A, S, P)$ is a $\Pe$-contraction if and only if $(A, S\slash 2, S\slash 2, P)$ is an $\Q$-contraction.
		\item $(S, P)$ is a $\Gamma$-contraction if and only if $(0, S\slash 2, S\slash 2, P)$ is an $\Q$-contraction.
		
		\item $(A, X_3)$ is a commuting pair of contractions if and only if $(A, 0, 0, X_3)$ is an $\Q$-contraction.
	\end{enumerate}
\end{thm}

Having established the failure of rational dilation on $\mathbb H$, it is natural to ask under what conditions an $\mathbb H$-contraction still admits an $\mathbb H$-isometric dilation.  Related conditional dilation problems for $\E$ and $\Pe$ were studied in \cite{Bhattacharyya-01} and \cite{PalN}, respectively. Motivated by these works, we obtain necessary and sufficient conditions for an $\mathbb H$-contraction $(A,X_1,X_2,X_3)$ to admit an $\mathbb H$-isometric dilation $(V,V_1,V_2,V_3)$ with $V_3$ being the minimal isometric dilation of $X_3$. Our characterization is formulated in terms of the fundamental operators of the $\mathbb \E$-contraction $(X_1, X_2, X_3)$ and two sequences of auxiliary operators. We denote by $[A, B]=AB-BA$ for operators $A$ and $B$. The following theorem gives a precise characterization of the existence of such a dilation.

	\begin{thm}\label{thm:main-dilation}
	Let $(A, X_1, X_2, X_3)$ be an $\mathbb{H}$-contraction on a Hilbert space $\mathcal{H}$ and let $F_1, F_2$ be the fundamental operators of the $\E$-contraction $(X_1, X_2, X_3)$. Then $(A, X_1, X_2, X_3)$ admits an $\mathbb{H}$-isometric dilation $(V, V_1, V_2, V_3)$ with $V_3$ being the minimal isometric dilation of $X_3$ if and only if there exist sequences $(Z_{n1})_{n=2}^\infty$ and $(Z_n)_{n=2}^\infty$ of operators acting on $\mathcal{H}$ and $\mathcal{D}_{X_3}$ respectively such that $[F_1, F_2]=0= [F_1, F_1^*]-[F_2, F_2^*]$ and the following hold:
	
	\begin{minipage}[t]{0.45\textwidth}
		\smallskip
		\begin{equation*}
			\begin{split}
				& 1. \ Z_{21}X_3+Z_2D_{X_3}=D_{X_3}A, \\
				& 3.  \ Z_{21}X_2+Z_2F_1^*D_{X_3}=F_1^*D_{X_3}A+F_2Z_{21} , \\
				& 5.  \ [Z_2, F_2]=0 , \\
				& 7.  \ Z_{21}X_1+Z_2F_2^*D_{X_3}=F_2^*D_{X_3}A+F_1Z_{21} , \\
				& 9. \ [Z_2, F_1]=0, \\
				& 11. \ D_{A}^2-X_1^*X_1=\overset{\infty}{\underset{n=2}{\sum}}Z_{n1}^*Z_{n1}+D_{X_3}F_2F_2^*D_{X_3},\\
				& 13. \ \overset{\infty}{\underset{n=2}{\sum}}Z_{n}^*Z_{n}=I-F_1^*F_1-F_2F_2^*, \\
			\end{split}
		\end{equation*}	
	\end{minipage}
	\begin{minipage}[t]{0.4\textwidth}
		\smallskip
		\begin{equation*}
			\begin{split}
				& 2. \ Z_{n1}=Z_{n+1, 1}X_3+Z_{n+1}D_{X_3} \ (n \geq 2) , \\
				& 4.  \ Z_{n1}X_2+Z_nF_1^*D_{X_3}=F_1^*Z_{n-1, 1}+F_2Z_{n1} \ (n \geq 3), \\
				& 6. \ [Z_n, F_2]=[F_1^*, Z_{n-1}] \ (n \geq 3),\\		
				& 8.  \ Z_{n1}X_1+Z_nF_2^*D_{X_3}=F_2^*Z_{n-1, 1}+F_1Z_{n1} \ (n \geq 3), \\
				& 10. \ [Z_n, F_1]=[F_2^*, Z_{n-1}] \ (n \geq 3), \\
				& 12.  \ \overset{\infty}{\underset{n=2}{\sum}}Z_{n}^*Z_{n+k,1}=0=\overset{\infty}{\underset{n=2}{\sum}}Z_{n+k+1}^*Z_{n} \ (k \geq 1),\\
				& 14. \ \overset{\infty}{\underset{n=2}{\sum}}Z_{n1}^*Z_{n}+D_{X_3}F_2F_1=0=\overset{\infty}{\underset{n=2}{\sum}}Z_{n+1}^*Z_{n}+F_2F_1. 
			\end{split}
		\end{equation*}	
	\end{minipage}
\end{thm}

In Section \ref{sec_05}, we turn to the operator theory on $\mathbb P$. We show that several results established in \cite{PalN} can be recovered directly from the corresponding operator theory on $\Q$. In particular, using the connection between $\mathbb P$-contractions and $\mathbb H$-contractions from Theorem \ref{thm_connectII}, we give alternative proofs of the characterizations of $\mathbb P$-unitaries and $\mathbb P$-isometries as well as the decomposition results for $\mathbb P$-isometries and $\mathbb P$-contractions. We also recover the conditional dilation theorem presented in \cite{PalN} for $\mathbb P$-contractions and derive a further dilation result as a consequence of Theorem \ref{thm:main-dilation}.

\medskip 

\noindent \textbf{Note}. The first arXiv version of \cite{Pal_Oper_hexa} was split into two parts. The results from Theorem 7.4 through Remark 7.8 of that version appear in Section \ref{sec_dilation} of the present article.

	\section{Failure of rational dilation on hexablock and pentablock}\label{sec_counter}

	\noindent The success or failure of rational dilation on a bounded domain in $\C^n$ is a significantly challenging problem. Recently, the failure of rational dilation on tetrablock was established in \cite{Mandal}. This can be used to show that the rational dilation does not succeed on the hexablock. To do so, we recall the following description of $\Q$-unitaries and $\Q$-isometries from the literature. 
	
	\begin{thm}[\cite{Pal_Oper_hexa}, Theorems 3.5 \& 4.4 and \cite{AthavaleIII}, Proposition 2]\label{thm_Q_unitary}
	A commuting quadruple $\underline{N}=(N_0,N_1,N_2,N_3)$ of operators is an $\mathbb H$-unitary $($resp., $\mathbb H$-isometry$)$ if and only if $(N_0,N_1)$ is a $\mathbb B_2$-unitary $($resp., $\mathbb B_2$-isometry$)$ and $(N_1,N_2,N_3)$ is an $\mathbb E$-unitary $($resp., $\mathbb E$-isometry$)$. Also, a commuting pair $(V_1, V_2)$ of operators acting is a $\B_2$-isometry if and only if  $V_1^*V_1+V_2^*V_2=I$.
	\end{thm}

Now, assume that $(X_1, X_2, X_3)$ is an $\E$-contraction on a Hilbert space $\HS$ that does not admit a dilation to an $\E$-unitary. The existence of such an $\E$-contraction is guaranteed from \cite{Mandal}. It then follows from Theorem \ref{thm_connectII} that $(0, X_1, X_2, X_3)$ is an $\mathbb{H}$-contraction. Let if possible, $(N_0, N_1, N_2, N_3)$ acting on a space $\mathcal{K}$ be an $\Q$-unitary dilation of $(0, X_1, X_2, X_3)$. By Theorem \ref{thm_Q_unitary}, $(N_1, N_2, N_3)$ is an $\E$-unitary.  Let $f \in \operatorname{Rat}(\EC)$ and define $g(z_0, z_1, z_2, z_3)=f(z_1, z_2, z_3)$. Then $g \in \operatorname{Rat}(\CQ)$ as the last three components of an element in $\CQ$ belong to $\EC$. Consequently,
	\[
	f(X_1, X_2, X_3)=g(0, X_1, X_2, X_3)=P_\HS g(N_0, N_1, N_2, N_3)|_\HS=P_\HS f(N_1, N_2, N_3)|_\HS.
	\]
	Thus, $(X_1, X_2, X_3)$ dilates to an $\E$-unitary, which is a contradiction. Hence, rational dilation fails on $\Q$. However, this argument does not provide an explicit example of such an $\Q$-contraction. 
	
	\smallskip 
	
	In this section, we construct explicit $\Q$-contraction and	$\Pe$-contraction that do not admit $\Q$-unitary and $\Pe$-unitary dilations, respectively. We also present matrix-valued polynomials for which the corresponding matricial von Neumann inequalities fail. Our construction is based on the failure of rational dilation on the two-dimensional ball $\B_2$ from \cite{Misra_II, Misra} and thus provides another route to the failure of rational dilation on $\Q$. For clarity, we briefly recall the construction from \cite{Misra}.

	\begin{eg}[\cite{Misra}, Example 2.2 and Theorem 2.3]\label{eg_Misra}
		Consider the commuting matrices given by
		\[
		T_1=
		\begin{pmatrix}
			0&1&0\\
			0&0&0\\
			0&0&0
		\end{pmatrix},
		\qquad
		T_2=
		\begin{pmatrix}
			0&0&1\\
			0&0&0\\
			0&0&0
		\end{pmatrix}
		\]
Note that $\sigma_T(T_1, T_2)=\{(0, 0)\}$ and $T_1^2=T_2^2=T_1T_2=T_2T_1=0$. Consequently, we have that
		\[
		f(T_1,T_2)
		=
		\begin{pmatrix}
			f(0, 0)&\partial_1f(0, 0)&\partial_2f(0, 0)\\
			0&f(0, 0)&0\\
			0&0&f(0, 0)
		\end{pmatrix}
		\]
		for every polynomial $f\in\mathbb C[z_1,z_2]$. Here, $\partial_j f(0,0)$ denotes the partial derivative of $f$ with respect to the $j$-th variable evaluated at $(0,0)$. For $c, a_1, a_2 \in \C$, it is not difficult to see that 
		\begin{align}\label{eqn_esti_1}
		\left\|
		\begin{pmatrix}
			c&a_1&a_2\\
			0&c&0\\
			0&0&c
		\end{pmatrix}
		\right\|\leq1
		\quad \text{if and only if} \quad 
		\sqrt{|a_1|^2+|a_2|^2}\leq(1-|c|^2).
		\end{align}
Let $p\in\mathbb C[z_1,z_2]$. If $\|p\|_{\infty, \overline{\B}_2}=0$, then $\|p(T_1, T_2)\| \leq \|p\|_{\infty, \overline{\B}_2}$ holds trivially. Let $\|p\|_{\infty, \overline{\B}_2}>0$ and put $f=p\slash \|p\|_{\infty, \overline{\B}_2}$. We have by Schwarz lemma (see Chapter 8, Section 8.1 in \cite{Rudin}) for $\B_2$ that 
		\[
		\sqrt{|\partial_1f(0, 0)|^2+|\partial_2f(0, 0)|^2}
		\leq1-|f(0, 0)|^2.
		\]
		It now follows from \eqref{eqn_esti_1} that $\|f(T_1, T_2)\| \leq 1$ and thus $
		\|p(T_1,T_2)\| \leq \|p\|_{\infty, \overline{\B}_2}$. Hence, $\overline{\mathbb B}_2$ is a spectral set for $(T_1,T_2)$. Consider the matrix-valued polynomial $P(z_1, z_2)$ given by
		\[
		P(z_1,z_2)=
		\begin{pmatrix}
			z_1&z_2\\
			0&0
		\end{pmatrix} \quad \text{for which it follows that} \quad 	
		P(T_1,T_2)
		=
		\begin{pmatrix}
		0&1&0&0&0&1\\
		0&0&0&0&0&0\\
		0&0&0&0&0&0\\
		0&0&0&0&0&0\\
		0&0&0&0&0&0\\
		0&0&0&0&0&0
		\end{pmatrix}.
		\]
		Then $\|P(T_1,T_2)\|=\sqrt{2}$ and $\|P\|_{\infty, \overline{\B}_2}=1$. Thus, $\overline{\mathbb B}_2$ is
		not a complete spectral set for $(T_1,T_2)$. \qed 
	\end{eg}

	We now construct explicit counterexamples to show the failure of rational dilation on $\Q$ and $\Pe$.

\begin{eg}\label{eg_hexa}
	Let $(T_1, T_2)$ be the $\mathbb B_2$-contraction and  $P(z_1, z_2)$ be the matrix-valued polynomial as in Example \ref{eg_Misra}. It follows from Theorem \ref{thm_connectII} that $\underline{T}=(T_1, T_2, 0, 0)$ is an $\Q$-contraction acting on $\C^4$. For the matrix-valued polynomial $Q(z_1, z_2, z_3, z_4)=P(z_1, z_2)$, it follows from Example \ref{eg_Misra} that $\|Q(\underline{T})\|=\|P(T_1, T_2)\|=\sqrt{2}$. Since $(z_1, z_2) \in \overline{\B}_2$ for every $(z_1, z_2, z_3, z_4) \in \CQ$, we have that
	\[
	\|Q(z_1, z_2, z_3, z_4)\|=\|P(z_1, z_2)\|=\sqrt{|z_1|^2+|z_2|^2} \leq 1
	\]
	for every $(z_1, z_2, z_3, z_4) \in \CQ$ and thus $\|Q\|_{\infty, \CQ}\leq 1$. Hence, rational dilation fails on $\Q$. \qed
\end{eg}	

\begin{eg}
	Let $(T_1, T_2)$ be the $\mathbb B_2$-contraction as in Example \ref{eg_Misra}. It follows from Proposition 2.18 in \cite{PalN} that $(T_1, T_2, 0)$ is a $\Pe$-contraction acting on $\C^4$. Consider the matrix-valued polynomial
		\[
		F(z_1, z_2, z_3)=
		\begin{pmatrix}
			z_1&z_2/2\\
			0&0
		\end{pmatrix}.
		\]
		We have by Lemma 2.11 in \cite{PalN} that $(z_1, z_2/2)\in\overline{\mathbb B}_2$ for every $(z_1, z_2, z_3) \in \overline{\Pe}$. Therefore, 
		\[
		\|F(z_1, z_2, z_3)\|
		=
		\sqrt{|z_1|^2+\frac{|z_2|^2}{4}}
		\leq1
		\]
		for every $(z_1, z_2, z_3) \in \overline{\Pe}$ and thus $\|F\|_{\infty, \overline{\Pe}}\leq 1$. Next, we have
		\[
		F(T_1, T_2, 0)=
		\begin{pmatrix}
			T_1 & T_2/2\\
			0&0
		\end{pmatrix}=
		\begin{pmatrix}
			0&1&0&0&0&1/2\\
			0&0&0&0&0&0\\
			0&0&0&0&0&0\\
			0&0&0&0&0&0\\
			0&0&0&0&0&0\\
			0&0&0&0&0&0
		\end{pmatrix}.
		\]
		It is easy to see that $\|F(T_1, T_2, 0)\|=\sqrt{1+1\slash 2^2}=\sqrt{5}\slash 2>1$. Thus, rational dilation fails on $\Pe$.\qed 
\end{eg}

Thus, we established the failure of rational dilation on the four dimensional domain $\mathbb H$ and the three dimensional domain $\mathbb P$ by reducing the problem to the corresponding failure on the two-dimensional Euclidean ball $\mathbb B_2$.
	
	\section{Conditional dilation of $\Q$-contractions}\label{sec_dilation}
	
	\noindent We have proved the failure of rational dilation on $\Q$ in Section \ref{sec_counter}. In this Section, we find necessary and sufficient conditions for an $\Q$-contraction $(A, X_1, X_2, X_3)$ to admit an $\Q$-isometric dilation on the minimal dilation space of the contraction $X_3$ and then we explicitly construct such a dilation. Note that the existence of an $\Q$-isometric dilation guarantees the existence of an $\Q$-unitary dilation as every $\Q$-isometry has an extension to an $\Q$-unitary. Theorem \ref{thm_connectII} gives a connection between $\Q$-contractions and $\E$-contractions. Indeed, we have that if $(A, X_1, X_2, X_3)$ is an $\mathbb{H}$-contraction, then $(X_1, X_2, X_3)$ is an $\E$-contraction. For this reason, the rational dilation on $\E$ (see \cite{Bhattacharyya-01, PalI}) is expected to play a crucial role to study the dilation of an $\Q$-contraction. In \cite{Bhattacharyya-01}, an explicit conditional $\E$-isometric dilation was constructed for an $\E$-contraction. To explain this, we recall the notion of fundamental operators associated with $\E$-contractions.
	
	\begin{thm}[\cite{Bhattacharyya-01}, Theorem 1.3 and Corollary 4.2]\label{thm_fo}
		For an $\E$-contraction $(X_1, X_2, X_3)$, the fundamental equations $X_1-X_2^*X_3=D_{X_3}F_1D_{X_3}$ and $X_2-X_1^*X_3=D_{X_3}F_2D_{X_3}$ have unique solutions $F_1$ and $F_2$ in $\mathcal{B}(\mathcal{D}_{X_3})$. Also, the operator $F_1+F_2z$ has numerical radius at most $1$ for all $z \in \DC$. Moreover,  $F_1$ and $F_2$ satisfy the pair of operator equations
		\[
		D_{X_3}X_1=F_1D_{X_3}+F_2^*D_{X_3}X_3 \quad \text{and} \quad D_{X_3}X_2=F_2D_{X_3}+F_1^*D_{X_3}X_3.
		\]
	\end{thm}
	
	We now present the dilation theorem for a particular class of $\E$-contractions from \cite{Bhattacharyya-01}.
	
	\begin{thm}[\cite{Bhattacharyya-01}, Theorem 6.1]\label{thm6.2} 
		Let $(X_1, X_2, X_3)$ be an $\E$-contraction on a Hilbert space $\mathcal{H}$ with fundamental operators $F_1$ and $F_2$. Consider the operators $V_1, V_2$ and $V_3$ on $\mathcal{H}\oplus \ell^2(\mathcal{D}_{X_3})$ given by 
		\begin{equation*}	
			\begin{split}
				& \mathbb{V}_1(x_0, x_1, x_2, \dotsc)=(X_1h_0, F_2^*D_{X_3}h_0+F_1h_1, F_2^*h_1+F_1h_2, F_2^*h_2+F_1h_1, \dotsc),\\
				& \mathbb{V}_2(x_0, x_1, x_2, \dotsc)=(X_2h_0, F_1^*D_{X_3}h_0+F_2h_1, F_1^*h_1+F_2h_2, F_1^*h_2+F_2h_1, \dotsc),\\
				& \mathbb{V}_3(x_0, x_1, x_2, \dotsc)=(X_3h_0, D_{X_3}h_0,h_1, h_2, \dotsc). 
			\end{split}  
		\end{equation*}
		Then we have the following: 
		\begin{enumerate}
			\item $(\V_1, \V_2, \V_3)$ is a minimal $\E$-isometric dilation of $(X_1, X_2, X_3)$ if $[F_1, F_2]=0$ and $[F_1, F_1^*]=[F_2, F_2^*]$.
			\item If there an $\E$-isometric dilation $(W_1, W_2, W_3)$ of $(X_1, X_2, X_3)$ such that $W_3$ is a minimal isometric dilation of $X_3$, then $(W_1, W_2, W_3)$ is unitarily equivalent to $(\V_1, \V_2, \V_3)$. Also, $[F_1, F_2]=0$ and $[F_1, F_1^*]=[F_2, F_2^*]$.
		\end{enumerate}
	\end{thm}
	From here onwards, we fix the notation $(\V_1, \V_2, \V_3)$ for the $\E$-contraction as in Theorem \ref{thm6.2}. Clearly, with respect to the decomposition $\mathcal H \oplus \ell^2(\mathcal D_{X_3}) = \mathcal H \oplus \mathcal D_{X_3} \oplus \mathcal D_{X_3} \oplus \dots $, we have the following representation of the operators $\V_1, \V_2, \V_3$ :
	\begin{equation*}
		\mathbb{V}_1=  \begin{bmatrix} 
			X_1 & 0 & 0 &  \dotsc \\
			F_2^*D_{X_3} & F_1 & 0 & \dotsc \\
			0 & F_2^* & F_1 &  \dotsc\\
			0 & 0 & F_2^* &  \dotsc\\
			\dotsc & \dotsc & \dotsc  & \dotsc \\
		\end{bmatrix},  \quad 
		\mathbb{V}_2=  \begin{bmatrix} 
			X_2 & 0 & 0 &  \dotsc \\
			F_1^*D_{X_3} & F_2 & 0 &  \dotsc \\
			0 & F_1^* & F_2 & \dotsc\\
			0 & 0 & F_1^* &  \dotsc\\
			\dotsc & \dotsc  & \dotsc & \dotsc \\
		\end{bmatrix},  \quad 
		\mathbb{V}_3=  \begin{bmatrix} 
			X_3 & 0 & 0 &  \dotsc \\
			D_{X_3} & 0 &  0 & \dotsc \\
			0 & I & 0 &  \dotsc\\
			0 & 0 & I &  \dotsc\\
			\dotsc & \dotsc  & \dotsc & \dotsc \\
		\end{bmatrix}. 
	\end{equation*}
	
	We have proved in Proposition 4.17 of \cite{Pal_Oper_hexa} that a normal $\E$-contraction, i.e., an $\E$-contraction consisting of normal operators satisfy the hypothesis of part $(1)$ of Theorem \ref{thm6.2}. Consequently, we have an immediate corollary to Theorem \ref{thm6.2}.
	
	\begin{cor}
		A normal $\E$-contraction $(X_1, X_2, X_3)$ on a Hilbert space $\HS$ with fundamental operators $F_1$ and $F_2$ admits an $\E$-isometric dilation to $(\V_1, \V_2, \V_3)$ on $\mathcal{H} \oplus \ell^2(\mathcal{D}_{X_3})$. 
	\end{cor}	
	As discussed in the beginning of this section, if $(W, W_1, W_2, W_3)$ is an $\Q$-isometric dilation of an $\Q$-contraction $(A, X_1, X_2, X_3)$, then $(W_1, W_2, W_3)$ is an $\E$-isometric dilation of the $\E$-contraction $(X_1, X_2, X_3)$. It follows from  Theorem \ref{thm6.2} that if $W_3$ is the minimal isometric dilation of $X_3$, then $(W_1, W_2, W_3)$ is unitarily equivalent to $(\V_1, \V_2, \V_3)$. Taking cue from this, we now prove Theorem \ref{thm:main-dilation}, and find necessary and sufficient conditions such that $(A, X_1, X_2, X_3)$ dilates to an $\Q$-isometry of the form $(\V, \V_1, \V_2, \V_3)$ on $\mathcal{H} \oplus \ell^2(\mathcal{D}_{X_3})$ for an appropriate choice of $\V$.

\smallskip 

\noindent \textit{Proof of Theorem \ref{thm:main-dilation}.}
		Assume that an $\Q$-contraction $(A, X_1, X_2, X_3)$ acting on a Hilbert space $\mathcal{H}$ admits a dilation to an $\Q$-isometry $(V, V_1, V_2, V_3)$ on a Hilbert space $\mathcal{K}$ containing $\HS$, where $V_3$ is the minimal isometric dilation of $X_3$. It follows from Theorem \ref{thm_connectII} and Theorem \ref{thm_Q_unitary} that $(X_1, X_2, X_3)$ is an $\E$-contraction and $(V_1, V_2, V_3)$ is an $\E$-isometry respectively. Thus,  $(V_1, V_2, V_3)$ is an $\E$-isometric dilation of the $\E$-contraction $(X_1, X_2, X_3)$. We have by part (2) of Theorem \ref{thm6.2} that $[F_1, F_2]=0, [F_1, F_1^*]=[F_2, F_2^*]$ and the operators $V_1, V_2$ and $V_3$ (upto a unitary) are given by
		\begin{equation*}
			V_1=  \begin{bmatrix} 
				X_1 & 0 & 0 &  \dotsc \\
				F_2^*D_{X_3} & F_1 & 0 & \dotsc \\
				0 & F_2^* & F_1 &  \dotsc\\
				0 & 0 & F_2^* &  \dotsc\\
				\dotsc & \dotsc & \dotsc  & \dotsc \\
			\end{bmatrix},  \quad 
			V_2=  \begin{bmatrix} 
				X_2 & 0 & 0 &  \dotsc \\
				F_1^*D_{X_3} & F_2 & 0 &  \dotsc \\
				0 & F_1^* & F_2 & \dotsc\\
				0 & 0 & F_1^* &  \dotsc\\
				\dotsc & \dotsc  & \dotsc & \dotsc \\
			\end{bmatrix},  \quad 
			V_3=  \begin{bmatrix} 
				X_3 & 0 & 0 &  \dotsc \\
				D_{X_3} & 0 &  0 & \dotsc \\
				0 & I & 0 &  \dotsc\\
				0 & 0 & I &  \dotsc\\
				\dotsc & \dotsc  & \dotsc & \dotsc \\
			\end{bmatrix}
		\end{equation*}
		on the space $\mathcal K =\HS \oplus \mathcal D_{X_3} \oplus \mathcal D_{X_3} \oplus \dots$. Obviously, one can re-write $V_3=\begin{bmatrix}
			X_3 & 0\\
			C_3 & E_3
		\end{bmatrix}$ with respect to $\mathcal{K}=\mathcal{H} \oplus \ell^2(\mathcal{D}_{X_3})$, where 
		\[
		C_3=\begin{bmatrix}
			D_{X_3}\\
			0 \\
			0\\
			\dotsc
		\end{bmatrix} \ : \ \mathcal{H} \to \mathcal{D}_{X_3} \oplus \mathcal{D}_{X_3} \oplus \dotsc \quad \text{and} \quad E_3= \begin{bmatrix} 
			0 & 0 & 0 & \dotsc \\
			I & 0 & 0 &  \dotsc\\
			0 & I & 0 &  \dotsc\\
			\dotsc & \dotsc  & \dotsc & \dotsc \\
		\end{bmatrix} \ \ \text{on} \ \ \mathcal{D}_{X_3}\oplus \mathcal{D}_{X_3} \oplus \dotsc .
		\]
		Using the above block matrix form of $V_3$, one can easily show that $V$ and $V_3$ commute if and only if  $V_3$ has the block matrix form $\begin{bmatrix}
			A & 0\\
			C & E
		\end{bmatrix}$ with respect to the decomposition $\mathcal{K}=\mathcal{H} \oplus \ell^2(\mathcal{D}_{X_3})$	for some operators $C$ and $E$. Consequently, we can write\[
		V=  \begin{bmatrix} 
			A & 0 & 0 &  \dotsc \\
			Z_{21} & Z_{22} & Z_{23} &  \dotsc \\
			Z_{31} & Z_{32} & Z_{33} &  \dotsc \\
			\dotsc & \dotsc & \dotsc &  \dotsc \\
		\end{bmatrix}
		\]
		with respect to the decomposition $\mathcal{K} = \mathcal{H} \oplus \mathcal{D}_{X_3}\oplus \mathcal{D}_{X_3}\oplus \dotsc$.
		Some routine but laborious calculations give the following: 
		
		\[
		VV_3=  \begin{bmatrix} 
			AX_3 & 0 & 0 &  0 & \dotsc \\
			Z_{21}X_3+Z_{22}D_{X_3} & Z_{23} & Z_{24} & Z_{25}&  \dotsc \\
			Z_{31}X_3+Z_{32}D_{X_3} & Z_{33} & Z_{34} &  Z_{35}& \dotsc\\
			Z_{41}X_3+Z_{42}D_{X_3} & Z_{43} & Z_{44} &  Z_{45} & \dotsc\\
			\dotsc & \dotsc & \dotsc &  \dotsc & \dotsc  \\
		\end{bmatrix}
		\quad \text{and} \quad 
		V_3V=  \begin{bmatrix} 			X_3A & 0 & 0 &  0 & \dotsc \\
			D_{X_3}A & 0 & 0 & 0 & \dotsc \\
			Z_{21} & Z_{22} & Z_{23} & Z_{24} & \dotsc \\
			Z_{31} & Z_{32} & Z_{33} & Z_{34} & \dotsc \\
			\dotsc & \dotsc & \dotsc & \dotsc & \dotsc \\
		\end{bmatrix}.
		\]	
		This shows that $V$ and $V_3$ commute if and only if $V$ takes the form 
		\begin{equation}\label{eqnX}
			V=  \begin{bmatrix} 
				A & 0 & 0 & 0 & \dotsc \\
				Z_{21} & Z_2 & 0 & 0 & \dotsc \\
				Z_{31} & Z_3 & Z_2 & 0 & \dotsc \\
				Z_{41} & Z_4 & Z_3 & Z_2 & \dotsc \\
				\dotsc & \dotsc & \dotsc & \dotsc & \dotsc \\
			\end{bmatrix}\, 
		\end{equation}
		with respect to $\mathcal{K}=\mathcal{H} \oplus \mathcal{D}_{X_3}\oplus \mathcal{D}_{X_3}\oplus \dotsc$, where
		\begin{equation}\label{eqn6.2}
			Z_{21}X_3+Z_2D_{X_3}=D_{X_3}A \quad \text{and} \quad Z_{n1}=Z_{n+1, 1}X_3+Z_{n+1}D_{X_3}, \quad n=2,3, \dotsc.
		\end{equation}
		Again, straightforward computations show that 
		\[
		VV_2=  \begin{bmatrix} 
			AX_2 & 0 & 0 & 0 &  \dotsc \\
			Z_{21}X_2+Z_2F_1^*D_{X_3} & Z_2F_2 & 0 & 0 &  \dotsc \\
			Z_{31}X_2+Z_3F_1^*D_{X_3} & Z_3F_2+Z_2F_1^* & Z_2F_2 & 0 &  \dotsc \\
			Z_{41}X_2+Z_4F_1^*D_{X_3} & Z_4F_2+Z_3F_1^* & Z_3F_2+Z_2F_1^* & Z_2F_2 &  \dotsc \\
			Z_{51}X_2+Z_5F_1^*D_{X_3} & Z_5F_2+Z_4F_1^* & Z_4F_2+Z_3F_1^* & Z_3F_2+Z_2F_1^* &  \dotsc \\
			\dotsc & \dotsc & \dotsc & \dotsc & \dotsc \\
		\end{bmatrix}
		\]
		and
		\[ 
		V_2V=   \begin{bmatrix} 
			X_2A & 0 & 0 & 0 &  \dotsc \\
			F_1^*D_{X_3}A+F_2Z_{21} & F_2Z_2 & 0 & 0 &  \dotsc \\
			F_1^*Z_{21}+F_2Z_{31} & F_1^*Z_2+F_2Z_3 & F_2Z_2 & 0 &  \dotsc \\
			F_1^*Z_{31}+F_2Z_{41} & F_1^*Z_3+F_2Z_4 & F_1^*Z_2+F_2Z_3 & F_2Z_2  &  \dotsc \\
			F_1^*Z_{41}+F_2Z_{51} & F_1^*Z_4+F_2Z_5 & F_1^*Z_3+F_2Z_4 & F_1^*Z_2+F_2Z_3  &  \dotsc \\
			\dotsc & \dotsc & \dotsc & \dotsc & \dotsc \\
		\end{bmatrix}.
		\]
		Therefore, $V$ and $V_2$ commutes if and only if the following holds:
		
		\begin{minipage}[t]{0.43\textwidth}
			\smallskip
			\begin{equation*}
				\begin{split}
					& (a)  \ Z_{21}X_2+Z_2F_1^*D_{X_3}=F_1^*D_{X_3}A+F_2Z_{21} , \\
					& (c)  \ [Z_2, F_2]=0 , \\
				\end{split}
			\end{equation*}	
		\end{minipage}
		\begin{minipage}[t]{0.45\textwidth}
			\smallskip
			\begin{equation}\label{eqn6.3}
				\begin{split}
					& (b)  \ Z_{n1}X_2+Z_nF_1^*D_{X_3}=F_1^*Z_{n-1, 1}+F_2Z_{n1} \ (n \geq 3), \\
					& (d) \ [Z_n, F_2]=[F_1^*, Z_{n-1}] \  \ \ (n \geq 3).\\		
				\end{split}
			\end{equation}	
		\end{minipage}
		
		\noindent Similarly, one can show that $V$ and $V_1$ commute if and only if the following holds:
		
		\begin{minipage}[t]{0.45\textwidth}
			\smallskip
			\begin{equation*}
				\begin{split}
					& (a)  \ \ Z_{21}X_1+Z_2F_2^*D_{X_3}=F_2^*D_{X_3}A+F_1Z_{21} , \\
					& (c)  \ [Z_2, F_1]=0 , \\
				\end{split}
			\end{equation*}	
		\end{minipage}
		\begin{minipage}[t]{0.5\textwidth}
			\smallskip
			\begin{equation}\label{eqn6.3II}
				\begin{split}
					& (b)  \ Z_{n1}X_1+Z_nF_2^*D_{X_3}=F_2^*Z_{n-1, 1}+F_1Z_{n1} \ (n \geq 3), \\
					& (d) \ [Z_n, F_1]=[F_2^*, Z_{n-1}] \  \ \ (n \geq 3).\\		
				\end{split}
			\end{equation}	
		\end{minipage}

		Again, a sequence of routine computations yield
		\[
		V^*V=  \begin{bmatrix} 
			A^*A+\overset{\infty}{\underset{n=2}{\sum}}Z_{n1}^*Z_{n1} & \overset{\infty}{\underset{n=2}{\sum}}Z_{n1}^*Z_{n} & \overset{\infty}{\underset{n=2}{\sum}}Z_{n+1, 1}^*Z_{n} & \overset{\infty}{\underset{n=2}{\sum}}Z_{n+2, 1}^*Z_{n} & \dotsc \\
			\\
			\overset{\infty}{\underset{n=2}{\sum}}Z_{n}^*Z_{n1} & \overset{\infty}{\underset{n=2}{\sum}}Z_{n}^*Z_{n} & \overset{\infty}{\underset{n=2}{\sum}}Z_{n+1}^*Z_{n}  & 
			\overset{\infty}{\underset{n=2}{\sum}}Z_{n+2}^*Z_{n} & \dotsc \\
			\\
			\overset{\infty}{\underset{n=2}{\sum}}Z_{n}^*Z_{n+1, 1} & \overset{\infty}{\underset{n=2}{\sum}}Z_{n}^*Z_{n+1} & \overset{\infty}{\underset{n=2}{\sum}}Z_{n}^*Z_{n}  & 
			\overset{\infty}{\underset{n=2}{\sum}}Z_{n+1}^*Z_{n} & \dotsc \\
			\\
			\overset{\infty}{\underset{n=2}{\sum}}Z_{n}^*Z_{n+2, 1} & \overset{\infty}{\underset{n=2}{\sum}}Z_{n}^*Z_{n+2} & \overset{\infty}{\underset{n=2}{\sum}}Z_{n}^*Z_{n+1}  & 
			\overset{\infty}{\underset{n=2}{\sum}}Z_{n}^*Z_{n} & \dotsc \\
			
			\dotsc & \dotsc & \dotsc & \dotsc  & \dotsc \\
		\end{bmatrix}
		\]
		and
		\[
		V_1^*V_1=  \begin{bmatrix} 
			X_1^*X_1+D_{X_3}F_2F_2^*D_{X_3} & D_{X_3}F_2F_1 & 0 & 0  & \dotsc \\
			F_1^{*}F_2^*D_{X_3} & F_1^*F_1+F_2F_2^* & F_2F_1 & 0  & \dotsc \\
			0 & F_1^{*}F_2^* & F_1^*F_1+F_2F_2^* & F_2F_1 & \dotsc\\
			0 & 0 & F_1^{*}F_2^* & F_1^*F_1+F_2F_2^* &  \dotsc\\
			\dotsc & \dotsc & \dotsc & \dotsc  & \dotsc \\
		\end{bmatrix}.
		\]
		Hence, $V^*V+V_1^*V_1= I$ if and only if the following holds:
		\begin{equation}\label{eqn6.4}
			\left.\begin{split}
				& (a) \quad I-A^*A-X_1^*X_1=\overset{\infty}{\underset{n=2}{\sum}}Z_{n1}^*Z_{n1}+D_{X_3}F_2F_2^*D_{X_3},\\
				& (b) \quad
				\overset{\infty}{\underset{n=2}{\sum}}Z_{n}^*Z_{n}=I-(F_1^*F_1+F_2F_2^*),\\
				& (c) \quad \overset{\infty}{\underset{n=2}{\sum}}Z_{n}^*Z_{n+k,1}=0=\overset{\infty}{\underset{n=2}{\sum}}Z_{n+k+1}^*Z_{n} \quad  \text{for} \ k=1,2, \dotsc,\\
				& (d) \quad \overset{\infty}{\underset{n=2}{\sum}}Z_{n1}^*Z_{n}+D_{X_3}F_2F_1=0=\overset{\infty}{\underset{n=2}{\sum}}Z_{n+1}^*Z_{n}+F_2F_1.\\
			\end{split}\right\}
		\end{equation}
		Combining things together, the necessary part follows from (\ref{eqn6.2}) -- (\ref{eqn6.4}). Conversely, assume that the operator equations in the statement of the theorem hold. Set $V$ as in \eqref{eqnX} and 
		\begin{equation*}
			V_1=  \begin{bmatrix} 
				X_1 & 0 & 0 &  \dotsc \\
				F_2^*D_{X_3} & F_1 & 0 & \dotsc \\
				0 & F_2^* & F_1 &  \dotsc\\
				0 & 0 & F_2^* &  \dotsc\\
				\dotsc & \dotsc & \dotsc  & \dotsc \\
			\end{bmatrix},  \quad 
			V_2=  \begin{bmatrix} 
				X_2 & 0 & 0 &  \dotsc \\
				F_1^*D_{X_3} & F_2 & 0 &  \dotsc \\
				0 & F_1^* & F_2 & \dotsc\\
				0 & 0 & F_1^* &  \dotsc\\
				\dotsc & \dotsc  & \dotsc & \dotsc \\
			\end{bmatrix},  \quad 
			V_3=  \begin{bmatrix} 
				X_3 & 0 & 0 &  \dotsc \\
				D_{X_3} & 0 &  0 & \dotsc \\
				0 & I & 0 &  \dotsc\\
				0 & 0 & I &  \dotsc\\
				\dotsc & \dotsc  & \dotsc & \dotsc \\
			\end{bmatrix}
		\end{equation*}	
		on the space $\mathcal{H} \oplus \mathcal{D}_{X_3}\oplus \mathcal{D}_{X_3}\oplus \dotsc=\mathcal{H} \oplus \ell^2(\mathcal{D}_{X_3})$. It follows from part(1) of Theorem \ref{thm6.2} that $(V_1, V_2, V_3)$ is an $\E$-isometry on $\mathcal{H} \oplus \ell^2(\mathcal{D}_{X_3})$. Capitalizing the same computations as in (\ref{eqn6.2}) -- (\ref{eqn6.4}), we have that $(V, V_1, V_2, V_3)$ is a commuting quadruple of operators and $V^*V+V_1^*V_1=I$.	Consequently, we have by Theorem \ref{thm_Q_unitary} that $(V, V_1, V_2, V_3)$ is an $\Q$-isometry. It is evident that $(A^*, X_1^*, X_2^*, X_3^*)=(V^*|_{\HS}, V_1^*|_{\HS}, V_2^*|_{\HS}, V_3^*|_{\HS})$ and so, $(V, V_1, V_2, V_3)$ dilates $(A, X_1, X_2, X_3)$. The proof is now complete.	\qed 
		
\medskip 

One can relax the conditions in Theorem \ref{thm:main-dilation} to obtain sufficient conditions for a particular dilation of an $\Q$-contraction as presented below. 
	
	\begin{thm}\label{thm6.9}
		Let $(A, X_1, X_2, X_3)$ be an $\Q$-contraction on a Hilbert space $\mathcal{H}$ and let $F_1, F_2$ be fundamental operators of the $\E$-contraction $(X_1, X_2, X_3)$ satisfying $[F_1, F_2]=0$ and $[F_1, F_1^*]=[F_2, F_2^*]$. If there are two operators $Y_2, Y_3\in \mathcal B(\mathcal{D}_{X_3})$ satisfying the following:
		
		\begin{minipage}[t]{0.5\textwidth}
			\smallskip
			\begin{equation*}
				\begin{split}
					& (1') \ \ Y_3D_{X_3}X_3+Y_2D_{X_3}=D_{X_3}A, \\
					& (3')  \ \ [Y_3, F_1^*]=[Y_3, F_2^*]=0 , \\
					& (5')  \ \ [Y_3, F_2]-[F_1^*, Y_2]=[Y_3, F_1]-[F_2^*, Y_2]=0, \\
					& (7') \ \ I-A^*A-X_1^*X_1=D_{X_3}\left(Y_3^*Y_3+F_2F_2^*\right)D_{X_3} ,\\		
				\end{split}
			\end{equation*}	
		\end{minipage}
		\begin{minipage}[t]{0.5\textwidth}
			\smallskip
			\begin{align}\label{eqn7}
				\begin{split}
					& (2') \ \  [Y_2, F_2]=[Y_2, F_1]=0 ,  \\ 
					& (4')  \ \  Y_3^*Y_2+F_2F_1=0, \\
					& (6') \ \ Y_2^*Y_2+Y_3^*Y_3=I-(F_1^*F_1+F_2F_2^*),\\
				\end{split}
			\end{align}	
		\end{minipage}
		then $(\V, \V_1, \V_2, \V_3)$ on $\mathcal
		H \oplus \ell^2(\mathcal{D}_{X_3})$ is a minimal $\Q$-isometric dilation of $(A, X_1, X_2, X_3)$, where 
		\[
		\V=  \begin{bmatrix} 
			A & 0 & 0 & 0 & \dotsc \\
			Y_3D_{X_3} & Y_2 & 0 & 0 & \dotsc \\
			0 & Y_3 & Y_2 & 0 & \dotsc\\
			0 & 0 & Y_3 & Y_2 & \dotsc\\
			\dotsc & \dotsc & \dotsc & \dotsc & \dotsc \\
		\end{bmatrix}.
		\]
	\end{thm}
	\begin{proof} The minimality is obvious if we prove that $(\V, \V_1, \V_2, \V_3)$ is an $\Q$-isometric dilation of $(A, X_1, X_2, X_3)$. The latter holds because $\V_3$ acting on $\HS \oplus \ell^2(\mathcal D_{X_3}) $ is the minimal isometric dilation of $X_3$. We substitue in \eqref{eqnX} the following:
		\[
		Z_{21}=Y_3D_{X_3}, \quad Z_2=Y_2, \quad Z_3=Y_3 \quad \text{and} \quad Z_{n1}=0=Z_{n+1} \quad \text{for} \ n \geq 3.
		\]
		Then the conditions $(1), (11), (13)$ and $(14)$ in Theorem \ref{thm:main-dilation} become $(1'), (7'), (6')$ and $(4')$ respectively in the statement of this theorem. Furthermore, conditions $(5)$ and $(9)$ in Theorem \ref{thm:main-dilation} provide condition $(2')$ of this theorem.  Also, conditions $(4)$ and $(8)$ in Theorem \ref{thm:main-dilation} give condition $(3')$ of this theorem. Similarly, one obtains condition $(5')$ for this theorem from conditions $(6)$ and $(10)$ in Theorem \ref{thm:main-dilation}. Also, conditions $(2)$ and $(12)$ of Theorem \ref{thm:main-dilation} become redundant. Finally, conditions $(3)$ and $(7)$ from Theorem \ref{thm:main-dilation} reduce to the operator equations given by 
		\begin{equation}\label{eqn_707}
			Y_3D_{X_3}X_2+Y_2F_1^*D_{X_3}=F_1^*D_{X_3}A+F_2Y_3D_{X_3} \ \ \text{and} \ \ 		Y_3D_{X_3}X_1+Y_2F_2^*D_{X_3}=F_2^*D_{X_3}A+F_1Y_3D_{X_3}
		\end{equation}
		respectively. Then the operator $\V$ takes the block-matrix form as in the statement of this theorem. Thus, to ensure that $(\V, \V_1, \V_2, \V_3)$ is an $\Q$-isometric dilation of $(A, X_1, X_2, X_3)$ in view of Theorem \ref{thm:main-dilation}, we need to prove \eqref{eqn_707} since the other conditions are precisely the hypotheses of this theorem. To begin with, we have by Theorem \ref{thm_fo} that $F_1$ and $F_2$ satisfy the pair of operator equations
		\begin{equation}\label{eqn_708}
			D_{X_3}X_1=F_1D_{X_3}+F_2^*D_{X_3}X_3 \quad \text{and} \quad D_{X_3}X_2=F_2D_{X_3}+F_1^*D_{X_3}X_3.
		\end{equation}
		Then
		\begin{align*}
			\begin{split}
				F_1^*D_{X_3}A
				&=F_1^*Y_3D_{X_3}X_3+F_1^*Y_2D_{X_3} \quad \quad \qquad [\text{by condition} \ (1') \ \text{in} \ \eqref{eqn7}]\\
				&=Y_3F_1^*D_{X_3}X_3+F_1^*Y_2D_{X_3} \quad \quad \qquad [\text{by condition} \ (3') \ \text{in} \ \eqref{eqn7}]\\
				&=Y_3(D_{X_3}X_2-F_2D_{X_3})+F_1^*Y_2D_{X_3} \ \ \ [\text{by} \ \eqref{eqn_708}]\\
				&=Y_3D_{X_3}X_2-(Y_3F_2-F_1^*Y_2)D_{X_3}\\
				&=Y_3D_{X_3}X_2-(F_2Y_3-Y_2F_1^*)D_{X_3} \quad \ [\text{by condition} \ (5') \ \text{in} \ \eqref{eqn7}]\\
			\end{split}
		\end{align*}		
		and 
		\begin{align*}
			\begin{split}
				F_2^*D_{X_3}A
				&=F_2^*Y_3D_{X_3}X_3+F_2^*Y_2D_{X_3} \quad \quad \qquad [\text{by condition} \ (1') \ \text{in} \ \eqref{eqn7}]\\
				&=Y_3F_2^*D_{X_3}X_3+F_2^*Y_2D_{X_3} \quad \quad \qquad [\text{by condition} \ (3') \ \text{in} \ \eqref{eqn7}]\\
				&=Y_3(D_{X_3}X_1-F_1D_{X_3})+F_2^*Y_2D_{X_3} \ \ \ [\text{by} \ \eqref{eqn_708}]\\
				&=Y_3D_{X_3}X_1-(Y_3F_1-F_2^*Y_2)D_{X_3}\\
				&=Y_3D_{X_3}X_1-(F_1Y_3-Y_2F_2^*)D_{X_3} \quad \ [\text{by condition} \ (5') \ \text{in} \ \eqref{eqn7}]\\
			\end{split}
		\end{align*}		
		which establishes \eqref{eqn_708} and the proof is now complete. 		
	\end{proof}
	
	\begin{rem}\label{rem:last-section}
		The conditional dilations as in Theorems \ref{thm:main-dilation} \& \ref{thm6.9} determine a class of $\Q$-contractions $(A, X_1, X_2, X_3)$ that admit a dilation  to $\Q$-isometries on the minimal isometric dilation space for $X_3$. However, the concerned dilation space put forth certain limitations to these theorems. Below we provide examples to show that Theorems \ref{thm:main-dilation} \& \ref{thm6.9} provide dilations to non-trivial classes of $\Q$-contractions and also at the same time they are not applicable for some $\Q$-contractions.
		
		\begin{enumerate}
			
			\item Let $T$ be a contraction such that $D_TT=0$. By Theorem \ref{thm_connectII}, $(A, X_1, X_2, X_3)=(T, 0, 0, 0)$  is an $\Q$-contraction. Clearly, $(X_1, X_2, X_3)$ is an $\E$-contraction and has fundamental operators $F_1=F_2=0$. A straightforward computation shows that $(Y_2, Y_3)=(T, D_T)$ is a solution to the equations in (\ref{eqn7}). Consequently, $(A, X_1, X_2, X_3)$  admits a $\Q$-isometric dilation $(\V, \V_1, \V_2, \V_3)$ given as in Theorem \ref{thm6.9}.
			
			\smallskip
			
			\item We have by Theorem \ref{thm_connectII} that $(I, 0, 0, T)$ is an $\Q$-contraction for any contraction $T$ and $(0, 0, T)$ is an $\E$-contraction such that fundamental operators satisfy $F_1, F_2=0$. A few steps of simple calculations show that the choice of $Y_2=I$ and $Y_3=0$ is a solution to (\ref{eqn7}). Thus, the $\Q$-contraction $(A, X_1, X_2, X_3)=(I, 0, 0, T)$ admits an $\Q$-isometric dilation $(\V, \V_1, \V_2, \V_3)$ given as in Theorem \ref{thm6.9}. 
			\smallskip
			
			\item On the other hand, $(A, X_1, X_2, X_3)=(0,0, 0, I)$ on a Hilbert space $\HS$ is an $\Q$-contraction since it is a commuting normal quadruple and $\sigma_T(A, X_1, X_2, X_3)=\{ (0,0, 0, 1) \} \subset \overline{\Q}$. Clearly, the minimal isometric dilation space of $X_3$ is $\mathcal{H}$ itself. If $(A, X_1, X_2, X_3)$ is to admit an $\Q$-isometric dilation on this space, then the quadruple itself has to be an $\Q$-isometry. However, we have by Theorem \ref{thm_Q_unitary} that such a quadruple cannot be an $\Q$-isometry since $A^*A+X_1^*X_1=0$. Hence, $(0,0, 0, I)$ does not dilate to an $\Q$-isometry on the minimal isometric dilation space of the last component.
			
		\end{enumerate} 
	\end{rem}

	\section{Operator theory on the pentablock}\label{sec_05}
	
	\noindent In this section, we show that several results from the literature on $\Pe$-contractions follow directly from the corresponding theory of the hexablock developed in \cite{Pal_Oper_hexa} and Section \ref{sec_dilation} of the present paper. In particular, Theorem \ref{thm_connectII} together with the following result from \cite{PalN} ensures that results for the hexablock can be capitalized to obtain corresponding results for the pentablock. 

	\begin{thm}[\cite{PalN}, Corollaries 3.9 \& 4.7]\label{thm_7001}
		For a commuting triple $(A, S, P)$ of operators acting on a Hilbert space $\HS$, the following hold:
		\begin{enumerate}
			\item[$(1)$] $(A, S, P)$ is a $\Pe$-unitary if and only if $(A, S\slash 2, S\slash 2, P)$ is an $\Q$-unitary.
			
			\item[$(2)$] $(A, S, P)$ is a $\Pe$-isometry if and only if $(A, S\slash 2, S\slash 2, P)$ is an $\Q$-isometry.
			
		\end{enumerate} 
	\end{thm}
	
We give an alternative proof of the characterization of $\Pe$-unitaries from Theorem 4.2 of \cite{PalN}.
	
	\begin{thm}\label{thm_P_unitary}
		Let $(A, S, P)$ be a commuting triple of bounded linear operators. Then the following are equivalent:
		\begin{enumerate}
			\item $(A, S, P)$ is a $\mathbb{P}$-unitary;
			
			\item $A^*$ is subnormal, $(S, P)$ is a $\Gamma$-unitary and $A^*A=I-\frac{1}{4}S^*S$;
			
			\item $(S, P)$ is a $\Gamma$-unitary and 
			$
			A^*A=I-\frac{1}{4}S^*S$ and $AA^*=I-\frac{1}{4}SS^*$;
			
			\item $(A, S\slash 2)$ is a $\B_2$-unitary and $(S, P)$ is a $\Gamma$-unitary;
			
			\item There is a $2 \times 2$ unitary block matrix $U=[U_{ij}]$, where $U_{ij}$ are commuting normal operators, such that $U_{11}=U_{22}$ and 
			$
			(A, S, P)=(U_{21}, U_{11}+U_{22}, U_{11}U_{22}-U_{12}U_{21}).
			$
		\end{enumerate}
	\end{thm}
	
	\begin{proof}
		By Theorem \ref{thm_7001}, $(A, S, P)$ is a $\Pe$-unitary if and only if $(A, S\slash 2, S\slash 2, P)$ is a $\Q$-unitary. The desired conclusion follows from Theorem \ref{thm_Q_unitary} and the fact that $(S, P)$ is a $\Gamma$-unitary if and only if $(S\slash 2, S\slash 2, P)$ is an $\E$-unitary.
	\end{proof}	
	
	Next, we recover the description of $\Pe$-isometries presented as Theorem 5.7 in \cite{PalN}. 
	
	\begin{thm}\label{thm_P_isometry}
		A commuting triple $(V_1, V_2, V_3)$ of operators is a $\mathbb{P}$-isometry if and only if $(V_1, V_2\slash 2)$ is a $\B_2$-isometry and $(V_2, V_3)$ is a $\Gamma$-isometry.
	\end{thm}
	
	\begin{proof}
		By Theorem \ref{thm_7001}, $(A, S, P)$ is a $\Pe$-isometry if and only if $(A, S\slash 2, S\slash 2, P)$ is an $\Q$-isometry. Also, $(S,P)$ is a $\Gamma$-isometry if and only if $(S/2,S/2,P)$ is an $\E$-isometry. The conclusion follows directly from these two equivalences.
	\end{proof}
	
	We now recover the Wold decomposition for $\Pe$-isometries as in Theorem 5.11 of \cite{PalN}. 
	
	\begin{thm}\label{Wold_Pe}
		Let $(A, S, P)$ be a $\mathbb{P}$-isometry on a Hilbert space $\mathcal{H}$. Then there is a unique orthogonal decomposition $\mathcal{H}=\mathcal{H}^{(u)} \oplus \mathcal{H}^{(c)}$ into closed joint reducing subspaces $\mathcal{H}^{(u)}$ and $\mathcal{H}^{(c)}$ such that  $\left(A|_{\HS^{(u)}}, S|_{\HS^{(u)}}, P|_{\HS^{(u)}}\right)$ is a $\Pe$-unitary and $\left(A|_{\HS^{(c)}}, S|_{\HS^{(c)}}, P|_{\HS^{(c)}}\right)$ is a pure $\Pe$-isometry.
	\end{thm}
	
	\begin{proof}
		Consider the operator quadruple given by 
		$
		(V_0, V_1, V_2, V_3)=(A, S\slash 2, S\slash 2, P).
		$ 
		It follows from Theorem \ref{thm_7001} that
		$(V_0, V_1, V_2, V_3)$ is an $\Q$-isometry. By Theorem 4.10 in \cite{Pal_Oper_hexa}, there is a unique orthogonal decomposition $\mathcal{H}=\mathcal{H}^{(u)} \oplus \mathcal{H}^{(c)}$ such that $\mathcal{H}^{(u)}, \mathcal{H}^{(c)}$ are reducing subspaces of $V_0, V_1, V_2, V_3$ and the following hold.
		\begin{enumerate}
			\item $(V_0|_{\HS^{(u)}}, V_1|_{\HS^{(u)}}, V_2|_{\HS^{(u)}},V_3|_{\HS^{(u)}})$ is an $\Q$-unitary.
			\item   $(V_0|_{\HS^{(c)}}, V_1|_{\HS^{(c)}}, V_2|_{\HS^{(c)}},V_3|_{\HS^{(c)}})$ is a pure $\Q$-isometry.
		\end{enumerate}		
		Consequently, $\mathcal{H}^{(u)}, \mathcal{H}^{(c)}$ are joint reducing subspaces for $A, S, P$. We have by Theorem \ref{thm_7001} that $(A|_{\mathcal{H}^{(u)}}, S|_{\mathcal{H}^{(u)}}, P|_{\mathcal{H}^{(u)}})$ is a $\Pe$-unitary and $\HS^{(u)}$ is the maximal such closed subspace of $\HS$. Let $\HS'$ be a closed joint reducing subspace of $A, S, P$ such that $(A|_{\HS'}, S|_{\HS'}, P|_{\HS'})$ is an $\Pe$-unitary. By Theorem \ref{thm_7001}, $(A, S\slash 2, S\slash 2, P)$ restricted to $\HS'$ is an $\Q$-unitary and so, $\HS' \subseteq \HS^{(u)}$. Hence, $\HS^{(u)}$ is the maximal joint reducing subspace of $A, S, P$ restricted to which $(A, S, P)$ acts as an $\Pe$-unitary. Let $\HS^{(c)}=\HS \ominus \HS^{(u)}$. The desired conclusion now follows from the maximality of $\HS^{(u)}$. 
	\end{proof}		
	
	Following the proof of Theorem \ref{Wold_Pe}, one can use Theorem \ref{thm_7001} and the canonical decomposition of $\Q$-contractions (Theorem 6.4 in \cite{Pal_Oper_hexa}) to recover the following canonical decomposition of a pentablock contraction, which was established as Theorem 6.4 in \cite{PalN}.
	
	\begin{thm}[Canonical decomposition of a $\Pe$-contraction]
		Let $(A, S, P)$ be a $\mathbb{P}$-contraction on a Hilbert space $\mathcal{H}$. Then $\mathcal{H}$ admits an orthogonal decomposition $\HS=\mathcal{H}^{(u)}\oplus \mathcal{H}^{(c)}$ into joint reducing subspaces $\mathcal{H}^{(u)}, \mathcal{H}^{(c)}$ of $A, S, P$ such that $(A|_{\mathcal{H}^{(u)}}, S|_{\mathcal{H}^{(u)}}, P|_{\mathcal{H}^{(u)}})$ is a $\mathbb{P}$-unitary and $(A|_{\mathcal{H}^{(c)}}, S|_{\mathcal{H}^{(c)}}, P|_{\mathcal{H}^{(c)}})$ is a completely non-unitary $\mathbb{P}$-contraction.
	\end{thm}	
	
Next, we present the dilation theorem for $\Pe$-contractions, which is Theorem 7.5 in \cite{PalN}.	To do so, we recall the notion of fundamental operator for a $\Gamma$-contraction introduced in \cite{Bhattacharyya}. For every $\Gamma$-contraction $(S, P)$ there is a unique operator $F \in \mathcal B(\mathcal D_P)$ with numerical radius at most one such that $S-S^*P=D_PFD_P$. The unique operator $F$ is called the fundamental operator of $(S,P)$.

		\begin{thm}\label{thm:main-dilation_P}
		Let $(A, S, P)$ be a $\mathbb{P}$-contraction on $\mathcal{H}$ and let $F$ be the fundamental operator of the $\Gamma$-contraction $(S, P)$. Then $(A, S, P)$ admits a $\mathbb{P}$-isometric dilation $(X,T,V)$ with $V$ being the minimal isometric dilation of $P$ if and only if there exist sequences $(X_{n1})_{n=2}^\infty$ and $(X_n)_{n=2}^\infty$ of operators acting on $\mathcal{H}$ and $\mathcal{D}_P$ respectively such that the following hold:
		
		\begin{minipage}[t]{0.45\textwidth}
			\smallskip
			\small{ 
				\begin{equation*}
				\begin{split}
					& \operatorname{C}1. \ X_{n1}=X_{n+1,1}P+X_{n+1}D_P \ \ (n\geq 2),\\
					& \operatorname{C}3. \ X_{21}S+X_2F^*D_P=F^*D_PA+FX_{21},\\
					& \operatorname{C}5. \ X_2F=FX_2,\\
					& \operatorname{C}7. \ D_A^2-\frac14S^*S
					=\sum_{n=2}^{\infty}X_{n1}^*X_{n1}
					+\frac14D_PFF^*D_P,\\
					& \operatorname{C}9. \ \sum_{n=2}^{\infty}X_n^*X_{n+k,1}
					=0=\sum_{n=2}^{\infty}X_{n+k+1}^*X_n
					\ \ (k\geq1)
				\end{split}
			\end{equation*}
			}
		\end{minipage}
		\begin{minipage}[t]{0.45\textwidth}
			\smallskip
			\small{
				\begin{equation*}
				\begin{split}
					& \operatorname{C}2. \ X_{21}P+X_2D_P=D_PA,\\
					& \operatorname{C}4. \ X_{n1}S+X_nF^*D_P
					=F^*X_{n-1,1}+FX_{n1}
					\ \ (n\geq3),\\
					& \operatorname{C}6. \ X_nF+X_{n-1}F^*
					=F^*X_{n-1}+FX_n
					\ \ (n\geq3),\\
					& \operatorname{C}8. \ \sum_{n=2}^{\infty}X_n^*X_n
					=I-\frac14(F^*F+FF^*),\\
					& \operatorname{C}10. \ \sum_{n=2}^{\infty}X_{n1}^*X_n
					+\frac{D_PF^2}{4}=0
					=\sum_{n=2}^{\infty}X_{n+1}^*X_n
					+\frac{F^2}{4}.
				\end{split}
			\end{equation*}
		}
		\end{minipage}
	
	\end{thm}

	\begin{proof}
		By Theorem \ref{thm_connectII}, $(A,S,P)$ is a $\Pe$-contraction if and only if
		$(A,S/2,S/2,P)$ is an $\mathbb H$-contraction. Also, $(S/2,S/2,P)$ is an $\mathbb E$-contraction and let $F_1, F_2$ be its fundamental operators. Then
		\[
		\frac{S-S^*P}{2}=D_PF_1D_P
		\quad\text{and}\quad
		\frac{S-S^*P}{2}=D_PF_2D_P.
		\]
		Since the fundamental operator of $(S, P)$ is unique, we have that $F_1=F_2=F\slash 2$. We now apply Theorem \ref{thm:main-dilation} to $(A,S/2,S/2,P)$. In this notation, we put
		$X_1=X_2=S\slash 2, X_3=P, F_1=F_2=F\slash 2, Z_{n1}=X_{n1}$ and $Z_n=X_n$ in the conditions (1)-(14) of Theorem \ref{thm:main-dilation}. The first two conditions of Theorem \ref{thm:main-dilation} give conditions $\operatorname{C}1$ and $\operatorname{C}2$. Conditions (3)--(6) as well as (7)--(10) of Theorem \ref{thm:main-dilation} give conditions $\operatorname{C}3$--$\operatorname{C}6$, respectively. Also, conditions 11, 12, 13 and 14 of Theorem \ref{thm:main-dilation} yield conditions $\operatorname{C}7$, $\operatorname{C}9$, $\operatorname{C}8$ and $\operatorname{C}10$, respectively.  The desired conclusion follows from Proposition 7.14 in \cite{Pal_Oper_hexa} which states that $(A, S, P)$ has a $\Pe$-isometric dilation if and only if $(A, S\slash 2, S\slash 2, P)$ has an $\Q$-isometric dilation.
	\end{proof}

	The following known dilation result(see Theorem 7.6 in \cite{PalN}) is recovered as a direct consequence of Theorem \ref{thm6.9} of the present article.
	
		\begin{thm}
		Let $(A, S, P)$ be a $\mathbb{P}$-contraction on a Hilbert space $\mathcal{H}$ and let $F$ be the fundamental operator of $(S, P)$. If there are two operators $Y_2, Y_3\in \mathcal B(\mathcal{D}_P)$ satisfying the following:
		
		\begin{minipage}[t]{0.5\textwidth}
			\smallskip
			\begin{equation*}
				\begin{split}
					& 1. \ \ Y_3D_PP+Y_2D_P=D_PA, \\
					& 3.  \ \ Y_2F=FY_2 , \\
					& 5.  \ \ Y_3F+Y_2F^*=FY_3+F^*Y_2 , \\
					& 7. \ \ I-A^*A-\frac{1}{4}S^*S=D_P\bigg(Y_3^*Y_3+\frac{1}{4}FF^*\bigg)D_P ,\\		
				\end{split}
			\end{equation*}	
		\end{minipage}
		\begin{minipage}[t]{0.5\textwidth}
			\smallskip
			\begin{equation*}
				\begin{split}
					& 2. \ \  Y_3F^*=F^*Y_3 , \\
					& 4.  \ \ Y_3^*Y_2+F^2 \slash 4=0, \\
					& 6. \ \ Y_2^*Y_2+Y_3^*Y_3=I-\frac{1}{4}(F^*F+FF^*),\\		
				\end{split}
			\end{equation*}	
		\end{minipage}
		
		then $(X,T_F,V_0)$ on $\mathcal
		H \oplus \ell^2(\mathcal{D}_P)$ is a minimal $\Pe$-isometric dilation of $(A, S, P)$, where
		\[
		X=  \begin{bmatrix} 
			A & 0 & 0 & 0 & \dotsc \\
			Y_3D_{P} & Y_2 & 0 & 0 & \dotsc \\
			0 & Y_3 & Y_2 & 0 & \dotsc\\
			0 & 0 & Y_3 & Y_2 & \dotsc\\
			\dotsc & \dotsc & \dotsc & \dotsc & \dotsc \\
		\end{bmatrix}, \; T_F=  \begin{bmatrix} 
			S & 0 & 0 & 0 & \dotsc \\
			F^*D_{P} & F & 0 & 0 & \dotsc \\
			0 & F^* & F & 0 & \dotsc\\
			0 & 0 & F^* & F & \dotsc\\
			\dotsc & \dotsc & \dotsc & \dotsc & \dotsc \\
		\end{bmatrix},  \;
		V_0=  \begin{bmatrix} 
			P & 0 & 0 & 0 & \dotsc \\
			D_{P} & 0 & 0 & 0 & \dotsc \\
			0 & I & 0 & 0 & \dotsc\\
			0 & 0 & I & 0 & \dotsc\\
			\dotsc & \dotsc & \dotsc & \dotsc & \dotsc \\
		\end{bmatrix}.
		\]
	\end{thm}
	 
\begin{proof}
By Theorem \ref{thm_connectII}, $(A, S\slash 2, S\slash 2, P)$ is an $\mathbb H$-contraction and let $F_1, F_2$ be the fundamental operators of $\E$-contraction $(S\slash 2, S\slash 2, P)$. It follows from the proof of Theorem \ref{thm:main-dilation_P} that $F_1=F_2=F\slash 2$. Putting $X_1=X_2= S\slash 2, X_3=P$ and  $F_1=F_2=F$ as in the seven conditions of Theorem \ref{thm6.9} gives the desired $\Pe$-isometric dilation. The minimality follows trivially since $V_0$ is the minimal isometric dilation of $P$. The proof is now complete.
\end{proof}	
	
\subsection*{Concluding remarks} The results in this article provide a clearer understanding of the dilation theory of the hexablock and the pentablock, establishing the failure of rational dilation on these domains while ensuring that certain dilation results remain possible under additional hypotheses.
	
\subsection*{Funding} The first named author is supported by the `Core Research Grant (CRG)' with Award No. CRG/2023/005223 of Anusandhan National Research Foundation (ANRF), Govt. of India. The work was carried out primarily while the second author was at IIT Bombay, where he was supported by the IIT Bombay RDF Grant (Project Code RI/0115-10001427) awarded to the first author. He is currently supported by an NBHM Postdoctoral Fellowship (Ref. No. 0204/9(10)/2026-R\&D-II/4805), awarded by the National Board for Higher Mathematics, Government of India.

\end{document}